\documentclass[12pt]{amsart}
\usepackage{amssymb}
\usepackage[all]{xy}
\usepackage{tikz}
\usepackage{amsmath}
\usepackage{xcolor}
\usepackage{tikz}
\usepackage{tikz-cd}
\usepackage{hyperref}

\numberwithin{equation}{section}
\input xy
\xyoption{all}

\newtheorem{lemma}{Lemma}[section]
\newtheorem{corollary}[lemma]{Corollary}
\newtheorem{theorem}[lemma]{Theorem}
\newtheorem{proposition}[lemma]{Proposition}

\theoremstyle{definition}
\newtheorem{remark}[lemma]{Remark}
\newtheorem{definition}[lemma]{Definition}

\newcommand{\E}{\mathcal E}
\newcommand{\A}{\mathcal A}
\newcommand{\X}{\mathcal X}
\newcommand{\M}{\mathcal M}
\newcommand{\PP}{\mathcal P}
\newcommand{\R}{\mathcal R}
\newcommand{\EE}{\mathbb{E}}
\newcommand{\Y}{\mathcal{Y}}
\newcommand{\bl}{\bullet}
\newcommand{\Res}{\hyperlink{cond:Res}{\textup{(Res)}}}
\newcommand{\Grd}{\hyperlink{cond:Grd}{\textup{(Grd)}}}
\DeclareMathOperator{\nE}{nE}
\DeclareMathOperator{\Mod}{Mod}
\DeclareMathOperator{\modd}{mod}

\DeclareMathOperator{\Tr}{Tr}
\DeclareMathOperator{\LL}{L}
\DeclareMathOperator{\ev}{ev}
\DeclareMathOperator{\op}{op}
\DeclareMathOperator{\Hom}{Hom}

\DeclareMathOperator{\gldim}{gl.dim}

\DeclareMathOperator{\id}{id}
\DeclareMathOperator{\Ext}{Ext}

\DeclareMathOperator{\Id}{Id}
\DeclareMathOperator{\Ker}{Ker}
\DeclareMathOperator{\Coker}{Coker}
\DeclareMathOperator{\Imm}{Im}

\DeclareMathOperator{\eff}{eff}

\DeclareMathOperator{\grr}{grade}
\DeclareMathOperator{\cogen}{cogen}
\DeclareMathOperator{\adm}{adm}
\DeclareMathOperator{\proj}{proj}

\newtheorem{question}[lemma]{Question}
\newtheorem*{theorem a*}{Theorem A}
\newtheorem*{theorem b*}{Theorem B}

\newcounter{diagram}
\numberwithin{diagram}{section}

\begin{document}

\title{Realizing additive categories as $n$-cluster tilting subcategories}

\author{Ramin Ebrahimi}
	\address{School of Mathematical Sciences, Zhejiang Normal University, Jinhua 321004, China}
	\email{rebrahimi@zjnu.edu.cn / ramin.ebrahimi1369@gmail.com}

\author{Jiaqun Wei}
	\address{School of Mathematical Sciences, Zhejiang Normal University, Jinhua 321004, China}
	\email{weijiaqun5479@zjnu.edu.cn}



\begin{abstract}
Let $\mathcal{M}$ be an idempotent complete additive category. In this paper, using the higher Auslander correspondence for exact categories, we give a classification of all possible realizations of $\mathcal{M}$ as an $n$-cluster tilting subcategory of an idempotent complete exact category in terms of resolving subcategories of the functor category. Then, using this result, we give a classification of all $n$-exact structures on $\mathcal{M}$.
\end{abstract}

\maketitle


\section{Introduction}
Exact categories were defined by Quillen by extracting intrinsic properties of extension-closed subcategories of abelian categories \cite{Q}. An exact category is an additive category $\mathcal{M}$ endowed with an exact structure $\mathcal{E}$ on it, that is, a class of short exact sequences (or kernel-cokernel pairs) satisfying some closure requirements.
Every exact structure contains all split short exact sequences, and the class of all such sequences itself defines an exact structure, called the minimal exact structure and denoted by $\mathcal E_{min}$. On the other hand, there exists a unique maximal exact structure $\mathcal E_{max}$ on $\mathcal M$ \cite{Ru}.

In general, there are many more exact structures between $\mathcal{E}_{min}$ and $\mathcal{E}_{max}$.
The classification of all exact structures on a given additive category has attracted considerable attention in recent years \cite{BBGH, B, En1, En2, FG, HKvR}. For technical reasons, the underlying additive category is usually assumed to be idempotent complete.

Higher homological algebra, originating in higher Auslander-Reiten theory \cite{I1,I2}, replaces short exact sequences with complexes of length $n+2$, where $n$ is a positive integer. The main objects of study are $n$-cluster tilting subcategories of triangulated, abelian, and exact categories.
The notion of an $n$-exact category was introduced by Jasso to axiomatize the structures of $n$-cluster tilting subcategories of exact categories \cite{J}.
An $n$-exact category is an additive category endowed with a class of $(n+2)$-term complexes satisfying some closure requirements, resembling the defining axioms for exact categories; see Definition \ref{2.2}.
In particular, setting $n=1$ recovers the notion of an exact category.

The following question is raised naturally.

\begin{question}
Let $\M$ be an idempotent complete additive category. How can one classify all $n$-exact structures on $\M$?
\end{question}
This question was investigated by Klapproth \cite{Klap}, who established a classification of $n$-exact structures in terms of certain extension-closed subcategories of a functor category satisfying stability conditions under $n$-pullbacks and $n$-pushouts. He also proved that every idempotent complete additive category admits a unique maximal $n$-exact structure.

In this paper, inspired by the work of Henrard, Kvamme, and van Roosmalen \cite{HKvR} on the classification of exact structures, we give a different characterization of $n$-exact structures on idempotent complete additive categories in terms of resolving subcategories of the functor category. Our main tool is the higher Auslander correspondence for exact categories established in \cite{ENI}.

By the recent work of Kvamme \cite[Corollary 5.6, Remark 5.9 and Corollary 6.9]{Kv}, every idempotent complete $n$-exact category is equivalent to an $n$-cluster tilting subcategory of an idempotent complete exact category in an essentially unique way. Thus, the problem of classifying $n$-exact structures on $\M$ can be reformulated as the problem of classifying all possible $n$-cluster tilting realizations of $\M$ in an idempotent complete exact category.

Let $\PP^{n+1}(\M)$ denote the full
subcategory of $\modd\M$
consisting of all functors $F$ that admit a projective
resolution of the form
\[
0\to \Hom_{\M}(-,M^{n+1})\to\Hom_{\M}(-,M^n)\to\cdots\to
\Hom_{\M}(-,M^0)\to F\to 0.
\]
Also, denote by $\underline{\modd}\M$
the projectively stable category of
$\modd\M$, and by
\[
\Tr:
\underline{\modd}\M
\longrightarrow
(\underline{\modd}\M^{op})^{\op}
\]
the Auslander--Bridger transpose. For a subcategory
$\X$ of $\modd\M$, we
denote by $\Tr(\mathcal X)$ the
subcategory of $\modd\M^{op}$
consisting of all functors that are isomorphic to
$\Tr(X)$ in the projectively stable
category for some $X\in\X$.

Our main result provides a classification of all
$n$-cluster tilting realizations of $\M$
in terms of resolving subcategories of
$\PP^{n+1}(\M)$. More precisely,
we prove the following theorem.

\begin{theorem}$($Theorem \ref{3.5}$)$
Let $\M$ be an idempotent complete additive category. There is a bijection between:
\begin{itemize}
\item[(1)]
Equivalence classes of pairs $(\E,j)$, where $\E$ is an idempotent complete exact category, $j:\M\hookrightarrow \E$ is a fully faithful functor, and $j(\M)$ is an $n$-cluster tilting subcategory of $\E$.
\item[(2)]
Subcategories $\X\subseteq\modd\M$ satisfying the following:
\begin{itemize}
    \item[(a)]
    $\X$ is a resolving subcategory of $\PP^{n+1}(\M)$ and $\Y:=\Tr(\X)$ is a resolving subcategory of $\PP^{n+1}(\M^{op})$.
    \item[(b)]
    Neither $\X$ nor $\Y$ contains an object of grade in $\{1,\ldots,n\}$.
\end{itemize}
\end{itemize}
Here, two pairs $(\E,j)$ and $(\E',j')$ are said to be equivalent if there exists an exact equivalence
$H:\E\to\E'$ such that $H\circ j
\cong j'$.
\end{theorem}
As a consequence of the above theorem and Kvamme's realization theorem, we obtain a classification of all $n$-exact structures on $\M$; see Corollary \ref{3.14}. For $n=1$, our classification recovers the result of Henrard, Kvamme, and van Roosmalen \cite[Theorem 5.10]{HKvR}.
\subsection*{Organization of the paper} Section 2 is devoted to preliminary materials on functor categories, $n$-exact categories and $n$-cluster tilting subcategories of exact categories. In particular, we recall the higher
Auslander correspondence for exact categories, which is our main tool for proving the main results.

In Section 3, we establish the main results. We first show that for an $n$-cluster tilting subcategory $\M$ of an idempotent complete exact category $\E$, the category of admissibly presented functors $\modd_{\adm}\M$ is the smallest resolving subcategory of $\PP^{n+1}(\M)$ containing $\eff\M$, and that it contains no object of grade in $\{1,\ldots,n\}$; see Proposition \ref{3.4}.
We then prove that the resolving and grade conditions, together with their dual counterparts in
$\PP^{n+1}(\M^{\op})$, characterize all idempotent complete $n$-Auslander exact categories whose subcategory of projective objects is equivalent to $\M$. Finally, using the higher Auslander correspondence, we establish our classification results for $n$-cluster tilting realizations and $n$-exact structures; see Theorem \ref{3.5} and Corollary \ref{3.14}.


\section{Preliminaries}
\subsection*{Notation and conventions}
Throughout this paper, $n$ is a positive integer.
All additive categories are assumed to be
essentially small, and all subcategories are
assumed to be full and closed under isomorphisms, unless otherwise stated.
Throughout, $\M$ denotes an idempotent
complete additive category.
The essential image of a functor
$j:\mathcal A\to\mathcal B$ is denoted by
$j(\mathcal A)$.

\subsection{Exact categories and $n$-cluster tilting subcategories}
Exact categories were introduced by Quillen in his fundamental paper on higher algebraic $K$-theory
\cite{Q}. For a comprehensive account of exact categories, we refer the reader to \cite{Bu}.

Let $\M$ be an additive category. A {\em short exact sequence} (or a {\em kernel-cokernel pair}) in $\M$ is a pair
of composable morphisms
\begin{equation}
X\overset{i}{\rightarrow}Y\overset{p}{\rightarrow}Z\notag
\end{equation}
such that $i$ is a kernel of $p$ and $p$ is a cokernel of $i$. 
An exact structure on $\M$ is a distinguished class $\mathcal{E}$ of short exact sequences, called {\em conflations} or {\em admissible short exact sequences}, satisfying some closure requirements. For the precise definition one can see \cite[Definition 2.1]{Bu} or one can put $n=1$ in Definition \ref{2.2}. 
A morphism that occurs as the kernel (resp. cokernel)
in an admissible short exact sequence is called an {\em admissible monomorphism} (resp. {\em admissible epimorphism}),
or an {\em inflation} (resp. {\em deflation}).
As usual, we depict inflations by $\rightarrowtail$
and deflations by $\twoheadrightarrow$.
A morphism $f:X\to Y$ is called {\em admissible} if it
admits a factorization $X\twoheadrightarrow I\rightarrowtail Y$ \cite[Definition 8.1]{Bu}.

A cochain complex
\[\cdots\xrightarrow{d^{n-2}} X^{n-1}\xrightarrow{d^{n-1}} X^{n}\xrightarrow{d^{n}}X^{n+1}\xrightarrow{d^{n+1}}\cdots\]
in an exact category $\M$ is called {\em acyclic} or
{\em exact} if each $d^i$ is admissible and $\Ker(d^{i+1})=\Imm(d^i)$, or equivalently it is a gluing of admissible short exact sequences.

We now recall the notion of an $n$-exact category, introduced by Jasso \cite{J} as a
higher-dimensional analogue of an exact category.
Throughout the following discussion, it is worth keeping in mind that setting $n=1$ recovers the classical notions of kernels, cokernels, short exact sequences, and exact categories.

Let $\mathcal{M}$ be an additive category and $g:Y\rightarrow Z$ a morphism in $\mathcal{M}$. A {\em weak kernel} of $g$ is a morphism $f:X\rightarrow Y$ such that for all $M \in \mathcal{M}$ the sequence of abelian groups
\begin{equation}
\Hom_\mathcal{M}(M,X)\xrightarrow{\Hom_\mathcal{M}(M,f)} \Hom_\mathcal{M}(M,Y)\xrightarrow{\Hom_\mathcal{M}(M,g)} \Hom_\mathcal{M}(M,Z) \notag
\end{equation}
is exact. The concept of {\em weak cokernel} is defined dually.

\begin{definition}
Let $\mathcal{M}$ be an additive category. A left $n$-exact sequence is a complex
\begin{equation}
X^0 \xrightarrow{d^0} X^1 \xrightarrow{d^1}\cdots \xrightarrow{d^{n-1}}X^n \xrightarrow{d^n} X^{n+1}\notag
\end{equation}
such that $d^{i-1}$ is a weak kernel of $d^{i}$ for all $i\in\{2,\ldots,n\}$, and $d^0$ is a kernel of $d^1$, or equivalently for every $M\in\M$ the induced sequence
\[
0 \rightarrow \Hom_\mathcal{M}(M,X^0) \rightarrow \Hom_\mathcal{M}(M,X^1) \rightarrow\cdots\rightarrow \Hom_\mathcal{\M}(M,X^n) \rightarrow \Hom_\mathcal{M}(M,X^{n+1}) \notag
\]
is exact. In this case, $(d^0,\ldots,d^{n-1})$ is called an {\em $n$-kernel} of $d^n$.
The concepts of {\em right $n$-exact sequence} and {\em $n$-cokernel} are defined dually. An {\em $n$-exact sequence} is a sequence that is both a right $n$-exact sequence and a left $n$-exact sequence.
\end{definition}

A morphism between two $n$-exact sequences is simply a morphism of complexes. We write $X^{\bl},\Y^{\bl}, \ldots$ for $n$-exact sequences and $f^{\bl}:X^{\bl}\rightarrow Y^{\bl}$ for a morphism of $n$-exact sequences. Such a morphism is called a weak isomorphism if $f^k$ and $f^{k+1}$ are isomorphisms for some $k\in\{0,\ldots,n+1\}$, where
$f^{n+2}:=f^0$ \cite[Definition 4.1]{J}.
	
Let
\begin{center}
\begin{tikzpicture}
	\node (X1) at (-4,1) {$X^{\bl}$};
	\node (X2) at (-2,1) {$X^0$};
	\node (X3) at (0,1) {$X^1$};
	\node (X4) at (2,1) {$\ldots$};
	\node (X5) at (4,1) {$X^{n-1}$};
	\node (X6) at (6,1) {$X^n$};
	\node (X7) at (-4,-1) {$Y^{\bl}$};
	\node (X8) at (-2,-1) {$Y^0$};
	\node (X9) at (0,-1) {$Y^1$};
	\node (X10) at (2,-1) {$\ldots$};
	\node (X11) at (4,-1) {$Y^{n-1}$};
	\node (X12) at (6,-1) {$Y^n$};
	\draw [->,thick] (X1) -- (X7) node [midway,left] {$f^{\bl}$};
	\draw [->,thick] (X2) -- (X8) node [midway,left] {$f^0$};
	\draw [->,thick] (X3) -- (X9) node [midway,left] {$f^1$};
	\draw [->,thick] (X5) -- (X11) node [midway,left] {$f^{n-1}$};
	\draw [->,thick] (X6) -- (X12) node [midway,left] {$f^n$};
	\draw [->,thick] (X2) -- (X3) node [midway,above] {$d_X^0$};
	\draw [->,thick] (X3) -- (X4) node [midway,above] {$d_X^1$};
	\draw [->,thick] (X4) -- (X5) node [midway,above] {$d_X^{n-2}$};
	\draw [->,thick] (X5) -- (X6) node [midway,above] {$d_X^{n-1}$};
	\draw [->,thick] (X8) -- (X9) node [midway,below] {$d_Y^0$};
	\draw [->,thick] (X9) -- (X10) node [midway,below] {$d_Y^1$};
	\draw [->,thick] (X10) -- (X11) node [midway,below] {$d_Y^{n-2}$};
	\draw [->,thick] (X11) -- (X12) node [midway,below] {$d_Y^{n-1}$};
	\end{tikzpicture}
	\end{center}
	be a morphism of complexes in an additive category. Recall that the {\em mapping cone}
	$C = C( f^{\bl})$ of $f^{\bl}$
	is the complex
	\begin{equation} \label{Cone}
		X^0 \xrightarrow{d_C^{-1}} X^1\oplus Y^0 \xrightarrow{d_C^0} \cdots \xrightarrow{d_C^{n-2}} X^n\oplus Y^{n-1}\xrightarrow{d_C^{n-1}} Y^n,
	\end{equation}
	where
	\begin{center}
		$d_C^k:=\begin{pmatrix}
			-d_X^{k+1}& 0\\\\
			f^{k+1} & d_Y^k
		\end{pmatrix}: X^{k+1}\oplus Y^k\to X^{k+2} \oplus Y^{k+1}$
	\end{center}
	for each
	$k\in \{0, \ldots, n-2\}$,
	and
	\[
d_C^{-1}:=
\begin{pmatrix}
-d_X^0\\
f^0
\end{pmatrix},
\qquad
d_C^{n-1}:=
\begin{pmatrix}
f^n & d_Y^{n-1}
\end{pmatrix}.
\]
	\begin{itemize}
		\item
		The above diagram is called an {\em$n$-pullback} of
		$Y^{\bl}$
		along
		$f^n$
		if the complex \eqref{Cone} is a left $n$-exact sequence.
		\item
		The above diagram is an {\em$n$-pushout} of
		$X^{\bl}$
		along
		$f^0$
		if the complex \eqref{Cone} is a right $n$-exact sequence \cite[Definition 2.11]{J}.
	\end{itemize}

Now we can define $n$-exact categories, which are higher-dimensional versions of exact categories.
\begin{definition}$($\cite[Definition 4.2]{J}$)$\label{2.2}
Let $\M$ be an additive category and let
$\mathcal{S}$ be a class of $n$-exact sequences in
$\M$. The members of $\mathcal{S}$ are called
{\em$\mathcal{S}$-admissible $n$-exact sequences}.
A morphism in $\M$ is called an
{\em$\mathcal S$-admissible monomorphism} (resp.
{\em$\mathcal S$-admissible epimorphism}) if it occurs
as the first (resp. the last) morphism of an
$n$-exact sequence in $\mathcal{S}$.
The class $\mathcal{S}$ is called an {\em$n$-exact structure}
on $\mathcal{M}$ if it is closed under weak isomorphisms of $n$-exact
sequences, and satisfies the following axioms:
\begin{itemize}
	\item[$(\nE0)$]
	The sequence $0\rightarrowtail 0\rightarrow \cdots\rightarrow 0\twoheadrightarrow 0$ is in $\mathcal{S}$.
	\item[$(\nE1)$]
	$\mathcal{S}$-admissible monomorphisms are closed under composition.
	\item[$(\nE1)^{\op}$]
	$\mathcal{S}$-admissible epimorphisms are closed under composition.
	\item[$(\nE2)$]
	For each $\mathcal{S}$-admissible $n$-exact sequence $X^0\rightarrow X^1\rightarrow \ldots\rightarrow X^n\rightarrow X^{n+1}$ and each morphism $X^0\rightarrow Y^0$, there exists an $n$-pushout diagram 
    \[\begin{tikzcd}
	{X^0} & {X^1} & \cdots & {X^n} & {X^{n+1}} \\
	{Y^0} & {Y^1} & \cdots & {Y^n}
	\arrow[from=1-1, to=1-2]
	\arrow[from=1-1, to=2-1]
	\arrow[from=1-2, to=1-3]
	\arrow[from=1-2, to=2-2]
	\arrow[from=1-3, to=1-4]
	\arrow[from=1-4, to=1-5]
	\arrow[from=1-4, to=2-4]
	\arrow[from=2-1, to=2-2]
	\arrow[from=2-2, to=2-3]
	\arrow[from=2-3, to=2-4]
\end{tikzcd}\]
such that $Y^0\rightarrow Y^1$ is an $\mathcal{S}$-admissible monomorphism.
\item[$(\nE2)^{op}$]
For each $\mathcal{S}$-admissible $n$-exact sequence $Y^0\rightarrow Y^1\rightarrow \cdots\rightarrow Y^n\rightarrow Y^{n+1}$ and each morphism $X^{n+1}\rightarrow Y^{n+1}$, there exists an $n$-pullback diagram 
\[\begin{tikzcd}
	& {X^1} & \cdots & {X^n} & {X^{n+1}} \\
	{Y^0} & {Y^1} & \cdots & {Y^n} & {Y^{n+1}}
	\arrow[from=1-2, to=1-3]
	\arrow[from=1-2, to=2-2]
	\arrow[from=1-3, to=1-4]
	\arrow[from=1-4, to=1-5]
	\arrow[from=1-4, to=2-4]
	\arrow[from=1-5, to=2-5]
	\arrow[from=2-1, to=2-2]
	\arrow[from=2-2, to=2-3]
	\arrow[from=2-3, to=2-4]
	\arrow[from=2-4, to=2-5]
\end{tikzcd}\]
such that $X^n\rightarrow X^{n+1}$ is an $\mathcal{S}$-admissible epimorphism.
	\end{itemize}
\end{definition}
	
An $n$-exact category is a pair $(\M,\mathcal S)$,
where $\M$ is an additive category and
$\mathcal S$ is an $n$-exact structure on $\M$.
When the $n$-exact structure is understood, we simply speak of {\em admissible $n$-exact sequences}, {\em admissible
monomorphisms}, and {\em admissible epimorphisms}.

We next recall the notion of an $n$-cluster tilting subcategory of an exact category. For this purpose, we need the following definitions. 

\begin{definition}\label{2.3}
Let $\mathcal{A}$ be an additive category and let $\mathcal{B}$ be a subcategory of $\mathcal{A}$.
\begin{itemize}
\item[(1)]
A {\em left $\mathcal{B}$-approximation} of an object $A\in\mathcal{A}$ is a morphism
$f : A\rightarrow B$ with
$B\in\mathcal B$ such that, for every
$B'\in\mathcal B$, the induced sequence
\[
\Hom_{\mathcal A}(B,B')\longrightarrow
\Hom_{\mathcal A}(A,B')\longrightarrow 0
\]
is exact. The notion of a {\em right
$\mathcal B$-approximation} is defined dually.
\item[(2)]
The subcategory $\mathcal{B}$ is called {\em covariantly finite} (resp. {\em contravariantly finite}) in $\mathcal{A}$ if every object $A\in\mathcal{A}$ admits a left (resp. right) $\mathcal{B}$-approximation.
\item[(3)]
The subcategory $\mathcal B$ is called
{\em functorially finite} in $\mathcal A$ if it is both
covariantly and contravariantly finite.
\item[(4)]
Suppose that $\mathcal{A}$ is an exact category.
    \begin{itemize}
        \item[(i)]
The subcategory $\mathcal B$ is called
{\em admissibly covariantly finite} if every object of
$\mathcal A$ admits an admissible left
$\mathcal B$-approximation. The notion of {\em admissibly
contravariantly finite} is defined dually.
        \item[(ii)]
The subcategory $\mathcal B$ is called
{\em generating} if every object $A\in\mathcal A$
admits a deflation $B\twoheadrightarrow A$
with $B\in\mathcal B$. The notion of a
{\em cogenerating} subcategory is defined dually.
    \end{itemize}
\end{itemize}
\end{definition}

\begin{definition}$($\cite[Definition 4.13]{J}$)$\label{2.4}
Let $\mathcal{E}$ be an exact category.
A subcategory $\mathcal{M}$ of $\mathcal{E}$ is called an {\em $n$-cluster tilting subcategory} if the following conditions are satisfied.
\begin{itemize}
\item[$(i)$]
Every object $E\in \mathcal{E}$ has a left $\mathcal{M}$-approximation by an admissible monomorphism $E\rightarrowtail M$.
\item[$(ii)$]
Every object $E\in \mathcal{E}$ has a right $\mathcal{M}$-approximation by an admissible epimorphism $M'\twoheadrightarrow E$.
\item[$(iii)$]
We have
\begin{align}
\mathcal{M}&=\{ E\in \mathcal{E} \mid \forall i\in \{1, \ldots, n-1 \},\, \Ext_{\mathcal{E}}^i(\mathcal{M},E)=0 \} \notag\\
&= \{ E\in \mathcal{E} \mid \forall i\in \{1, \ldots, n-1 \},\, \Ext_{\mathcal{E}}^i(E,\mathcal{M})=0 \}.\notag
\end{align}
\end{itemize}
Note that $\mathcal{E}$ itself is the unique $1$-cluster tilting subcategory of $\mathcal{E}$.
\end{definition}

If $\mathcal{M}$ is a generating and contravariantly finite subcategory of an exact category $\mathcal{E}$, for any $E\in\mathcal{E}$ there exists a right $\mathcal{M}$-approximation which is in addition a deflation, see \cite[Remark 2.8]{ENI}. The dual statement holds for cogenerating and covariantly finite subcategories.

\begin{remark}\label{2.5}
Let $\M$ be an $n$-cluster tilting subcategory of a weakly idempotent complete exact category $\E$.
By \cite[Theorem 2.6]{Kv}
(see also \cite[Theorem 4.14]{J}), the class of complexes
\[
0\to M^0\to M^1\to\cdots\to M^{n+1}\to 0
\]
with $M^i\in\M$ which are exact in $\E$ defines an $n$-exact structure on $\M$.
Without the assumption of weak idempotent
completeness of $\E$, the closure of the above class under homotopy equivalences gives an $n$-exact structure on $\M$;
see \cite[Theorem~8.1]{Kv}.
\end{remark}

The theory of localisation of abelian categories with respect to a Serre subcategory has been generalized to exact categories. In the following we briefly recall the definition, and refer to \cite{HvR2,HKvR} for more details.
\begin{definition}$($\cite[Definition 2.8]{HKvR}$)$\label{2.6}
Let $\mathcal{E}$ be an exact category. A full nonempty subcategory $\mathcal{S}\subseteq\mathcal{E}$ is called a {\em deflation-percolating subcategory} if the following axioms are satisfied:
\begin{itemize}
\item[\textbf{A1}]
The subcategory $\mathcal{S}$ is a {\em Serre subcategory} of $\mathcal{E}$, i.e. given a conflation $X\rightarrowtail Y\twoheadrightarrow Z$ in $\mathcal{E}$, we have
that $Y\in\mathcal{S} \Leftrightarrow X, Z \in\mathcal{S}.$
\item[\textbf{A2}]
All morphisms $f : X \rightarrow Y$ with $Y\in \mathcal{S}$ are admissible with $\Imm(f)\in\mathcal{S}$.
\end{itemize}
Dually, $\mathcal{S}$ is called an {\em inflation-percolating subcategory} if $\mathcal{S}^{op}$ is a deflation-percolating subcategory in $\mathcal{E}^{op}$. Finally, $\mathcal{S}$ is called a {\em percolating subcategory} if it is both deflation-percolating and inflation-percolating.
\end{definition}

Let $\mathcal S$ be a percolating subcategory of an exact category $\E$. A morphism $f:X\to Y$ in $\E$ is called a {\em weak
$\mathcal S$-isomorphism} if it is admissible and
$\Ker(f),\Coker(f)\in\mathcal S$.
We denote by $\Sigma_{\mathcal S}$ the class
of all weak $\mathcal S$-isomorphisms.

The class $\Sigma_{\mathcal S}$ is both a left and a right multiplicative system. Thus, the
localization $\Sigma_{\mathcal S}^{-1}\mathcal E$
admits an explicit description using the calculus of fractions. Moreover, it carries a natural exact structure with respect to which the localization functor
\[
Q:\ E\longrightarrow
\Sigma_{\mathcal S}^{-1}\E
\]
is exact and is universal among exact functors annihilating $\mathcal S$. We therefore denote
$\Sigma_{\mathcal S}^{-1}\E$ by
$\E/\mathcal S$.

Furthermore, $\mathcal S=\Ker(Q)$, and the
localization functor $Q$ reflects admissible
morphisms by \cite[Theorem~2.16]{HKvR}.

Torsion classes satisfying an extra property provide percolating subcategories. Let us first recall the definition of a torsion pair in an exact category.

\begin{definition}$($\cite[Definition 2.17]{HKvR}$)$\label{2.7}
A torsion pair in an exact category $\mathcal{E}$ is a pair $(\mathcal{T},\mathcal{F})$ of subcategories of $\mathcal{E}$ closed under isomorphism and satisfying the following conditions.
\begin{itemize}
\item[(1)]
 We have $\Hom_\mathcal{E}(T,F)=0$ for all $T\in\mathcal{T}$ and all $F\in \mathcal{F}$;
\item[(2)]
For any object $E\in \mathcal{E}$, there exists a conflation $T\rightarrowtail E\twoheadrightarrow F$ with $T\in\mathcal{T}$ and $F\in \mathcal{F}$.
\end{itemize}
\end{definition}

\begin{proposition}$($\cite[Proposition 2.22]{HKvR}$)$\label{2.8}
Let $(\mathcal{T},\mathcal{F})$ be a torsion pair in an exact category $\mathcal{E}$. If $\mathcal{T}$ satisfies axiom $\textbf{A2}$ in Definition \ref{2.6}, then $\mathcal{T}$ is a percolating subcategory of $\mathcal{E}$.
\end{proposition}

\subsection{Higher Auslander correspondence for exact categories}
In this subsection, we recall the higher Auslander correspondence for exact categories established
in \cite{ENI}, which is a central ingredient in the proofs of our main results.

Let $\M$ be an additive category and let
$\rm Ab$ denote the category of abelian
groups. The category of additive contravariant functors from $\M$ to $\rm Ab$ is an abelian category, denoted by $\Mod\M$.

Let $\M$ be an additive subcategory of an exact category $\E$. We denote by
\begin{align*}
\Upsilon_{\mathcal{M}}:&\mathcal{E}\longrightarrow \Mod\mathcal M  \notag \\
&X\longmapsto \Hom_{\mathcal{E}}(-,X)|_{\mathcal{M}} \notag
\end{align*}
the relative Yoneda functor.

\begin{definition}$($\cite{HKvR,ENI}$)$\label{2.9}
Let $\M$ be an additive subcategory of an exact category $\E$.
\begin{itemize}
\item[(1)]
A functor $F\in\Mod\M$ is called {\em finitely presented} if there exists an exact sequence
\begin{equation}
 \Upsilon_{\mathcal{M}}(M)\xrightarrow{\Upsilon_{\mathcal{M}}(f)}\Upsilon_{\mathcal{M}}(N)\rightarrow F\rightarrow 0,\label{pp} 
\end{equation}
in $\Mod\M$ for some morphism $f : M\rightarrow N$ in $\M$.
The subcategory of $\Mod\M$ consisting of all finitely presented functors is denoted by $\modd\M$.
\item[(2)]
A functor $F\in\Mod\M$ is called {\em admissibly presented} if there exists an exact sequence \eqref{pp}
in $\Mod\M$ for some admissible morphism $f : M\rightarrow N$ in $\E$ with $M,N\in\M$.
The subcategory of $\Mod\M$ consisting of all admissibly presented functors is denoted by $\modd_{\adm}\M$.
\item[(3)]
A functor $F\in\Mod\M$ is called {\em effaceable} if there exists an exact sequence
\eqref{pp}
in $\Mod\M$ for some deflation $f : M\twoheadrightarrow N$ in $\E$ with $M,N\in\M$.
The subcategory of $\Mod\M$ consisting of all effaceable functors is denoted by $\eff\mathcal{M}$.
\end{itemize}
\end{definition}

By Yoneda's lemma, the representable functors $\Upsilon_{\M}(M)$ with $M\in\M$ are projective
objects of $\Mod\M$.
In particular, the sequence \eqref{pp}
is a projective presentation of $F$.

In the following proposition we collect some important properties of admissibly presented functors and effaceable functors.
Recall that an exact category $\mathcal{E}$ is said to have {\em enough projective objects} if for every object $X\in \mathcal{E}$ there exists a projective object $P\in \mathcal{E}$ and a deflation $P\twoheadrightarrow X$.

\begin{proposition}\label{2.10}
Let $\M$ be a generating and contravariantly finite subcategory of an exact category $\E$.
\begin{itemize}
\item[(1)]
$($\cite[Lemma 3.3]{ENI}$)$
$\modd_{\adm}\M$ is an extension-closed subcategory of $\Mod\M$. Thus, $\modd_{\adm}\M$ inherits an
exact structure from $\Mod\M$.
\item[(2)]
$($\cite[Proposition 3.4]{ENI}$)$
The relative Yoneda functor $\Upsilon_{\M}$ induces a fully faithful functor
$\Upsilon_{\M}:\mathcal{E}\rightarrow \modd_{\adm}\M$.
\item[(3)]
$($\cite[Proposition 3.5]{ENI}$)$
Suppose that the exact category $\mathcal{E}$ has enough projective objects with $\mathcal{P}=\proj(\E)$. Then the functor $\Upsilon_{\mathcal{P}}:\mathcal{E}\rightarrow \Mod \mathcal{P}$ induces an equivalence of exact categories $\mathcal{E}\simeq \modd_{\adm}\mathcal{P}$.
\item[(4)]
$($\cite[Proposition 3.8(3)]{ENI}$)$
A functor $F\in\Mod\M$ belongs to $\eff\M$ if and only if there exists an exact sequence
\[
\Upsilon_{\M}(E)\xrightarrow{\Upsilon_{\M}(h)}\Upsilon_{\M}(E')\rightarrow F\rightarrow 0
\]
for some deflation $h:E\rightarrow E'$ in $\E$.
\end{itemize}
\end{proposition}

\begin{definition}\label{2.11}
Let $\mathcal{U}$ be an additive subcategory of an additive category $\mathcal{E}$.
\begin{itemize}
\item[(1)]
The {\em left $\Hom$-orthogonal subcategory of $\mathcal{U}$} is defined by
\[^{\bot}\mathcal{U}:=\{E\in\E|\Hom_{\mathcal{E}}(E,U)=0, \text{ for all } U\in \mathcal{U}\}.
\]
\item[(2)]
If $\E$ is an exact category, the subcategory of $\E$ {\em cogenerated by $\mathcal{U}$} is defined by
\[
\cogen(\mathcal{U}):=\{E\in\E\mid \text{ there exists an inflation } E\rightarrowtail U \text{ with } U\in\mathcal{U}\}.
\]
\end{itemize}
\end{definition}

Let $\E$ be an exact category and $\M\subseteq\E$ be an $n$-cluster tilting subcategory of $\E$. By Proposition \ref{2.10} $\modd_{\adm}\M$ inherits an exact structure from $\Mod\M$.
Also, $\eff\M$ is a percolating subcategory of $\modd_{\adm}\M$ \cite[Proposition 3.13]{ENI}. The following result is the exact-category version of higher Auslander's formula.

\begin{lemma}\label{2.12}
\begin{itemize}
\item[(1)]$($\cite[Proposition 3.14]{ENI}$)$
Let $\M$ be an $n$-cluster tilting subcategory of an exact category $\E$. Then $\Upsilon_{\M}:\E\rightarrow \modd_{\adm}\M$ admits a left adjoint $\LL_{\M}$ such that $\LL_{\M}\Upsilon_{\M}\cong\Id_{\E}$. Moreover $\LL_{\mathcal{M}}$ is an exact functor and induces an equivalence of exact categories
\[\modd_{\adm}\M/\eff\mathcal{M}\simeq \E.
\]
\item[(2)]$($\cite[Proposition 3.18]{ENI}$)$
For a functor $F\in\modd_{\adm}\M$
with a projective presentation
\[
\Upsilon_{\M}(M)\xrightarrow{\Upsilon_{\M}(f)}
\Upsilon_{\M}(N)\longrightarrow F\longrightarrow 0,
\]
where $f:M\to N$ is admissible in $\E$, we have
$\LL_{\M}(F)\cong\Coker(f)$.
Moreover, the component
\[
\eta_F:F\longrightarrow\Upsilon_{\M}\LL_{\M}(F)
\]
of the unit of the adjunction
$(\LL_{\M},\Upsilon_{\M})$ is admissible for every $F\in\modd_{\adm}\M$.
\end{itemize}
\end{lemma}
The following definition captures intrinsic properties of exact categories of the form $\modd_{\adm}\M$, for an $n$-cluster tilting subcategory $\M$ of an exact category.

\begin{definition}$($\cite[Definition 4.1]{ENI}$)$\label{2.13}
Let $\mathcal{A}$ be an exact category with enough projective objects $\mathcal{P}=\proj(\mathcal{A})$ and put $\mathcal{T}:={}^{\bot}\mathcal{P}$ and $\mathcal{F}:=\cogen(\mathcal{P})$. Then $\mathcal{A}$ is called an {\em $n$-Auslander exact category} if it satisfies the following conditions:
\begin{itemize}
\item[(1)]
$(\mathcal{T},\mathcal{F})$ is a torsion pair in $\mathcal{A}$.
\item[(2)]
$\mathcal{T}$ satisfies axiom $\textbf{A2}$ in Definition \ref{2.6}.
\item[(3)]
$\Ext_{\mathcal{A}}^{i}(^{\bot}\mathcal{P},\mathcal{P})=0$ for all $i\in\{1,\ldots,n\}$.
\item[(4)]
$\gldim(\mathcal{A})\leq n+1$.
\item[(5)]
$\mathcal{P}$ is an admissibly covariantly finite subcategory of $\mathcal{A}$.
\end{itemize}
\end{definition}
Note that $1$-Auslander exact categories are precisely Auslander exact categories in the sense of \cite[Definition 4.1]{HKvR}.

Let $\mathcal{A}$ be an $n$-Auslander exact category. By Proposition \ref{2.8} ${}^{\bot}\PP$ is a percolating subcategory of $\mathcal{A}$. We denote by
\[Q:\mathcal{A}\rightarrow \mathcal{A}/{}^{\bot}\PP\]
the associated localisation functor.

A pair $(\mathcal{E},\mathcal{M})$ consisting of an exact category $\mathcal{E}$ together with an $n$-cluster tilting subcategory $\mathcal{M}$ is called an {\em $n$-cluster tilting pair}. Two $n$-cluster tilting pairs $(\mathcal{E},\mathcal{M})$ and $(\mathcal{E}',\mathcal{M}')$ are said to be equivalent if there is an exact equivalence $F:\mathcal{E}\to\mathcal{E}'$ such that the restriction functor $F|_{\mathcal{M}}:\mathcal{M}\rightarrow\mathcal{M}'$ is also an equivalence.

The following theorem is the higher Auslander correspondence in the context of exact categories \cite{ENI}.

\begin{theorem}\label{2.14}
The following statements hold.
\begin{itemize}
\item[(1)]
Let $(\E,\M)$ be an $n$-cluster tilting pair. Then $\mathcal{A}:=\modd_{\adm}\M$ is an $n$-Auslander exact category.
\item[(2)]
Conversely, assume that $\A$ is an $n$-Auslander exact category with
$\PP=\proj(\A)$, and let
\[
Q:\A\longrightarrow\A/{}^{\perp}\PP
\]
be the localisation functor. Then the restriction
$Q|_{\PP}$ is fully faithful, and
$(\A/{}^{\perp}\PP,Q(\PP))$ is an
$n$-cluster tilting pair.
\end{itemize}
Furthermore, the assignments
\[
(\E,\M)\longmapsto\modd_{\adm}\M
\]
and
\[
\A\longmapsto
(\A/{}^{\perp}\PP,Q(\PP))
\]
induce mutually inverse bijections between the equivalence classes of $n$-cluster tilting pairs and the equivalence classes of $n$-Auslander exact categories.
\end{theorem}

\begin{remark}\label{2.15}
Let $(\E,\M)$ be an $n$-cluster tilting pair. Put $\A:=\modd_{\adm}\M$ and $\PP:=\proj(\A)$.
By \cite[Proposition 3.17]{ENI}, the Yoneda
functor induces an equivalence $\M\simeq\PP$,
and we have
\[
\eff\M={}^{\perp}\PP.
\]
\end{remark}

\section{The main results}
In this section we prove the main results.
We begin with the following higher-dimensional analogue of \cite[Corollary 3.18]{HKvR}.
Recall that a morphism $f:A\to A$ is called {\em idempotent} if $f^2=f$. An additive category $\E$ is called {\em idempotent complete} if every idempotent $f:A\to A$ splits, i.e. $f$ admits a factorization $f=sr$ such that $rs=\id_B$. An additive category is idempotent complete if and only if every idempotent admits a kernel. For exact categories, this is equivalent to every idempotent being admissible.

\begin{lemma}\label{3.1}
Let $(\E,\M)$ be an $n$-cluster tilting pair, and put $\A:=\modd_{\adm}\M$. 
Then $\E$ is idempotent complete if and only if $\A$ is idempotent complete.
\begin{proof}
By Lemma \ref{2.12} we have an adjoint pair
\[
\LL_{\M}:
\modd_{\adm}\M
\rightleftarrows
\E:\Upsilon_{M}
\]
such that $\LL_{\M}\Upsilon_{\M}\cong \Id_{\E}$. Also, $\LL_{\M}$ is the localisation of $\A$ with respect to  $\eff\M$.

Suppose first that $\E$ is idempotent complete and let $f$ be an idempotent in $\A$. Then the idempotent $\LL_{\M}(f)$ in $\E$ is admissible, and because the localisation functor reflects admissible morphisms, $f$ is also admissible. Consequently, $\A$ is idempotent complete.

Conversely, suppose that $\A$ is idempotent complete and let $g$ be an idempotent in $\E$. Then the idempotent $\Upsilon_{\M}(g)$ splits in $\A$. Since $\LL_{\M}\Upsilon_{\M}\simeq \Id_{\E}$, it follows that $g$ splits in $\E$.
\end{proof}
\end{lemma}

For an additive category $\M$, we denote by $\mathcal{P}^{n+1}(\M)$ the subcategory of $\modd\M$ consisting of all functors $F$ that admit a projective resolution of the form
\[
0\to \Hom_{\M}(-,M^{n+1})\rightarrow \Hom_{\M}(-,M^n)\rightarrow\cdots\to\Hom_{\M}(-,M^0)\rightarrow F\rightarrow 0
\]
in $\Mod\M$.
Note that $\PP^{n+1}(\M)\subseteq\Mod\M$ is closed under
extensions, direct summands, and kernels of
epimorphisms between its objects, see the proof of \cite[Lemma 5.3]{HKvR}.
In particular, it inherits an exact structure
from $\Mod\M$ and has enough
projective objects.

\begin{definition}$($\cite[Definition 5.1]{HKvR}$)$\label{3.2}
A subcategory of an exact category is called {\em resolving} if it is a generating subcategory and it is closed under extensions, direct summands, and kernels of deflations.
\end{definition}
We also use the following definition of grade from \cite{HKvR} (see also \cite{R}).

\begin{definition}\label{3.3}
The {\em grade} of a functor $F\in\Mod\M$
is defined by
\[
\grr F:=
\inf\{i\geq 0\mid
\Ext^i_{\Mod\M}
(F,\Hom_{\M}(-,M))\neq 0
\text{ for some }M\in\M\},
\]
where $\inf\varnothing:=\infty$. 
\end{definition}

The following is the higher-dimensional version of \cite[Proposition~5.4]{HKvR}.

\begin{proposition}\label{3.4}
Let $(\E,\M)$ be an $n$-cluster tilting pair with $\E$ idempotent complete, and put $\A:=\modd_{\adm}\M$. 
\begin{itemize}
\item[(1)]
$\mathcal{A}$ is the smallest resolving subcategory of $\mathcal{P}^{n+1}(\M)$ containing $\eff\M$.
\item[(2)]
No object in $\A$ has grade in $\{1,\ldots,n\}$.
\end{itemize}
\begin{proof}
(1) We first show that $\A$ is a resolving subcategory of $\PP^{n+1}(\M)$. Since $\A$ is an $n$-Auslander exact category and its projective objects are precisely the representable functors, we have $\A\subseteq\PP^{n+1}(\M)$.

Closure under direct summands follows from Lemma \ref{3.1}, and closure under extensions follows from Proposition \ref{2.10}(1). Moreover, since $\A$ contains all representable functors, it is generating in $\PP^{n+1}(\M)$.

To prove closure under kernels of deflations, by \cite[Lemma 2.5]{En1} it suffices to show that for every $F\in\A$ there exists an exact sequence
\[
0\to\Omega\to\Upsilon_{\M}(M_0)\xrightarrow{\pi}F\to 0
\]
with $\Omega\in\A$.
Choose a projective presentation
\[
\Upsilon_{\M}(M_1)\xrightarrow{\Upsilon_{\M}(f_1)}\Upsilon_{\M}(M_0)\xrightarrow{\pi}F\to 0
\]
such that $f_1$ is admissible. Let $k:K\rightarrowtail M_1$ be the kernel of $f_1$, and choose a right $\M$-approximation $g_2:M_2\twoheadrightarrow K$ which is a deflation. Then the admissible morphism $f_2:=kg_2$ induces an exact sequence
\[
\Upsilon_{\M}(M_2)\xrightarrow{\Upsilon_{\M}(f_2)}\Upsilon_{\M}(M_1)
\xrightarrow{\Upsilon_{\M}(f_1)}\Upsilon_{\M}(M_0)\xrightarrow{\pi}F\to 0.
\]
Consequently, $\Omega:=\Ker(\pi)$ is admissibly presented, as desired.

Now let $\R$ be a resolving subcategory of $\PP^{n+1}(\M)$ containing $\eff\M$. We show that $\A\subseteq\R$.

We first claim that $\Upsilon_{\M}(E)\in\R$ for every $E\in\E$. For $n=1$ this is clear. Suppose that $n\geq 2$. By \cite[Proposition 4.15]{J}, there exists an exact sequence
\[
0\to E\to M^1\to\cdots\to M^n\to 0
\]
with $M^i\in\M$ for every $i\in\{1,\ldots,n\}$. This sequence is obtained by gluing conflations
\[
E^i\rightarrowtail M^{i+1}\twoheadrightarrow E^{i+1},
\qquad 0\leq i\leq n-2,
\]
where $E^0:=E$ and $E^{n-1}:=M^n$.
By applying $\Upsilon_{\M}$ we obtain exact sequences
\[
0\to\Upsilon_{\M}(E^i)\to\Upsilon_{\M}(M^{i+1})\to\Upsilon_{\M}(E^{i+1})\to T^i\to 0,
\]
for every $i\in\{0,\ldots,n-2\}$, where $T^i\in\eff\M$ by Proposition \ref{2.10}(4).

Since $\Upsilon_{\M}(E^{n-1})=\Upsilon_{\M}(M^n)\in\R$, and $\R$ contains $\eff\M$ and is closed under kernels of deflations, backward induction gives $\Upsilon_{\M}(E^i)\in\R$ for every $i\in\{0,\ldots,n-1\}$. This proves the claim.

Now let $F\in\A$. By Lemma \ref{2.12}, the component
\[
\eta_F:F\longrightarrow\Upsilon_{\M} \LL_{\M}(F)
\]
of the unit of the adjunction $(\LL_{\M},\Upsilon_{\M})$ is admissible, and $\LL_{\M}(\eta_F)$ is an isomorphism. Consequently,
$\Ker(\eta_F),\Coker(\eta_F)\in\eff\M$.
Consider the exact sequence
\[
0\to\Ker(\eta_F)\to F\xrightarrow{\eta_F}\Upsilon_{\M} \LL_{\M}(F)
\to\Coker(\eta_F)\to 0.
\]
By the preceding claim, $\Upsilon_{\M} \LL_{\M}(F)\in\R$. Since $\R$ is closed under kernels of deflations, $\Imm(\eta_F)$ belongs to $\R$. Finally, closure under extensions gives $F\in\R$.

(2) Let $F\in\A$ have positive grade. Then
\[
\Hom_{\Mod\M}(F,\Upsilon_{\M}(M))=0
\]
for every $M\in\M$. Thus $F\in{}^\perp\PP$, where $\PP:=\proj(\A)$.

Since $\A$ is an $n$-Auslander exact category, we have
\[
\Ext^i_{\A}(F,P)=0
\]
for every $P\in\PP$ and $i\in\{1,\ldots,n\}$. Moreover, projective resolutions in $\A$ are also projective resolutions in $\Mod\M$. Hence
\[
\Ext^i_{\Mod\M}(F,P)\cong\Ext^i_{\A}(F,P)=0
\]
for every $P\in\PP$ and $i\in\{1,\ldots,n\}$. Therefore, $\grr F\geq n+1$.
\end{proof}
\end{proposition}

Before proceeding, we recall some terminology.
For a functor $F\in\Mod\M$, {\em the dual functor} $F^*\in\Mod\M^{\op}$ is defined by
\[
F^*(M)=\Hom_{\Mod\M}(F,\Hom_{\M}(-,M)).
\]
By Yoneda's lemma, the dual of $\Hom_{\M}(-,M)$ is naturally isomorphic to $\Hom_{\M}(M,-)$.

For every nonnegative integer $i$, we define the functor $\EE_{\M}^i(F)\in\Mod\M^{\op}$ by
\[
\EE^i_{\M}(F)(M)=\Ext^i_{\Mod\M}(F,\Hom_{\M}(-,M)).
\]
In particular, $\EE^0_{\M}(F)=F^*$, and for every positive integer $j$ we have
\[
\grr F\ge j\quad\Longleftrightarrow\quad F^*=\EE^1_{\M}(F)=\cdots=\EE^{j-1}_{\M}(F)=0.
\]
The corresponding definitions for functors
in $\operatorname{Mod}\M^{op}$ are analogous.

Given a projective presentation
\[
P_1\xrightarrow{d}P_0\rightarrow F
\rightarrow 0
\]
of a functor $F\in\modd\M$
by representable functors, its Auslander--Bridger
transpose is defined by
\[
\Tr(F):=
\Coker(P_0^*\xrightarrow{d^*}P_1^*).
\]
This construction defines a functor
\[
\Tr:
\underline{\modd}\M
\longrightarrow
(\underline{\modd}\M^{op})^{op},
\]
where $\underline{\modd}\M$
denotes the projectively stable category of
$\modd\M$.
The analogous construction for $\M^{op}$
gives a transpose in the reverse direction,
and $\Tr^2$ is naturally isomorphic
to the identity functor on the corresponding
projectively stable categories.
For more details, we refer the reader to
\cite{AB,HKvR}.

For a subcategory $\X$ of
$\modd\M$, we denote by
$\Tr(\X)$ the subcategory
of all functors in $\modd\M^{op}$
which are isomorphic in
$\underline{\modd}\M^{op}$
to $\Tr(X)$ for some
$X\in\X$.

Since resolving subcategories of
$\PP^{n+1}(\M)$ contain all representable
functors and are closed under direct summands,
for any such subcategory $\X$ we have
\begin{equation}\label{eqtr}
F\in\X
\quad\Longleftrightarrow\quad
\Tr(F)\in\Tr(\mathcal X).
\end{equation}
Indeed, suppose that $\Tr(F)\cong\Tr(X)$ in $\underline{\modd}\M^{\op}$ for some $X\in\X$. Applying $\Tr$ we have
\[
F\cong X \qquad (\text{ in } \underline{\modd}\M)
\]
Consequently, $F$ is a direct summand of $X\oplus P$ for some representable functor $P$. Since $X,P\in\X$ and $\X$ is closed under direct sums and direct summands, we have $F\in\X$.

For every $F\in\Mod\M$, there is
a natural evaluation morphism
$\ev_F:F\to F^{**}$.
If $F\in\modd\M$, this morphism
fits into the following exact sequence in
$\Mod\M$.
\begin{equation}\label{eq:AB}
0\longrightarrow \EE^1_{\M^{op}}(\operatorname{Tr}(F))
\longrightarrow F
\xrightarrow{\operatorname{ev}_F}F^{**}
\longrightarrow \EE^2_{\M^{op}}(\operatorname{Tr}(F))
\longrightarrow 0;
\end{equation}
see \cite[Proposition~5.8]{HKvR}
(see also \cite[Proposition~6.3]{AB}).

Let $\X$ be a full subcategory of
$\modd\M$, and put
$\Y:=\Tr(\X)$.
Motivated by \cite[Theorem 1.6]{HKvR} and Proposition \ref{3.4}, we introduce the following conditions:

\begin{description}
\item[\hypertarget{cond:Res}{(Res)}]
$\X$ is a resolving subcategory of
$\PP^{n+1}(\M)$, and
$\Y$ is a resolving subcategory of
$\PP^{n+1}(\M^{\op})$.

\item[\hypertarget{cond:Grd}{(Grd)}]
Neither $\X$ nor $\Y$ contains
an object of grade in $\{1,\ldots,n\}$.
\end{description}

Note that, if $\X$ satisfies \Res, by \eqref{eqtr} and the properties of $\Tr$, we have $\Tr(\Y)=\X$. In particular, the conditions \Res{} and \Grd{} are symmetric
with respect to $\X$ and $\Y$.

We are now ready to state our main theorem.

\begin{theorem}\label{3.5}
Let $\M$ be an idempotent complete additive category. There is a bijection between:
\begin{itemize}
\item[(1)]
Equivalence classes of pairs $(\E,j)$, where $\E$ is an idempotent complete exact category, $j:\M\hookrightarrow \E$ is a fully faithful functor, and $j(\M)$ is an $n$-cluster tilting subcategory of $\E$.
\item[(2)]
Subcategories $\X\subseteq\modd\M$ satisfying \Res{} and
\Grd.
\end{itemize}
Here, two pairs $(\E,j)$ and $(\E',j')$ are said to be equivalent if there exists an exact equivalence
$H:\E\to\E'$ such that $H\circ j
\cong j'$.
\end{theorem}

Let $(\E,j)$ be a pair as in Theorem \ref{3.5}(1).
Let $\X_j$ be the full subcategory of $\modd\M$ consisting of all functors admitting a projective
presentation
\[
\Hom_{\M}(-,M_1)\xrightarrow{\Hom_{\M}(-,f)}
\Hom_{\M}(-,M_0)\longrightarrow F\longrightarrow 0
\]
such that $j(f)$ is admissible in $\E$.

Under the identification of $\M$ with $j(\M)$ induced by $j$, the subcategory $\X_j$ corresponds
to $\modd_{\adm}j(\M)$, while $\Tr(\X_j)$
corresponds to $\modd_{\adm}j(\M)^{op}$.

Thus, by Proposition \ref{3.4} and its dual, $\X_j$ satisfies \Res{} and \Grd. Moreover, the assignment
\[
(\E,j)\longmapsto\X_j
\]
is well-defined on equivalence classes of pairs. For two equivalent pairs $(\E,j)$ and $(\E',j')$, using the natural isomorphism $H\circ j\cong j'$ we can easily see that $j(f)$ is admissible in $\E$ if and only if $j'(f)$ is admissible in $\E'$. Thus $\X_j=\X_{j'}$.

To construct the reverse assignment, we first show that every subcategory $\X$ of $\modd\M$ satisfying
\Res{} and \Grd{} is an $n$-Auslander exact category.
For this purpose, we verify the defining conditions one by one.

Note that if $\X\subseteq\modd\M$ satisfies
\Res{} and \Grd, then, being an extension-closed subcategory of $\Mod\M$, it inherits
an exact structure from $\Mod\M$.

Since $\X$ is resolving, it contains all
representable functors and has enough projective objects. By the idempotent completeness of $\M$,
the subcategory $\PP:=\proj(\X)$ consists precisely of the representable functors. Furthermore, we have
\[
{}^\perp\PP=\{F\in\X\mid F^*=0\}.
\]

\begin{proposition}\label{3.6}
Let $\X\subseteq \modd\M$ satisfy the condition \Res{} and let $F\in\X$. Choose a projective resolution
\[
0\to P_{n+1}\xrightarrow{d_{n+1}}P_n\xrightarrow{d_n}P_{n-1}\to\cdots\to P_1\xrightarrow{d_1}P_0\rightarrow F\to 0
\]
for $F$ by representable functors, and consider the complex
\[
P_0^*\xrightarrow{d_1^*}P^*_1\xrightarrow{d_2^*}\cdots \xrightarrow{d_n^*}P_n^*\xrightarrow{d_{n+1}^*}P_{n+1}^*\to 0
\]
in $\Mod\M^{\op}$.
For every $i\in\{1,\ldots,n+1\}$, put
\[
T_i:=\Coker(d_i^*)=\Tr(\Omega^{i-1}F),
\]
\[
B_i:=\Imm(d_i^*),
\qquad E_i:=\EE^i_{\M}(F),
\]
where $\Omega^0F:=F$. Also, put $B_{n+2}:=0$.
Then $F^*\in\Y$ and for every $i\in\{1,\ldots,n+1\}$ we have $T_i,B_i,E_i\in\Y$.
\begin{proof}
We have an exact sequence
\[
0\to F^*\to P_0^*\to P_1^*\to \Tr F\to 0.
\]
Since $\Y$ is a resolving subcategory and $\Tr F\in\Y$, we obtain $F^*\in\Y$. On the other hand, for every $i\in\{1,\ldots,n+1\}$ we have short exact sequences
\begin{align}
0\to B_i\to P_i^*\to T_i\to 0\label{ses1}\\
0\to E_i\to T_i\to B_{i+1}\to\label{ses2} 0
\end{align}
Since $\X$ is a resolving subcategory, it is closed under syzygies. Hence $T_i\in\Y$ for every $i\in\{1,\ldots,n+1\}$. Furthermore, because $\Y$ is a resolving subcategory, the above short exact sequences yield $B_i,E_i\in\Y$ for every $i$.
\end{proof}
\end{proposition}
By the above proposition and its dual, we have
\begin{align*}
F\in\X
\quad&\Longrightarrow\quad
F^*,\EE^1_{\M}(F),\ldots,
\EE^{n+1}_{\M}(F)\in\Y,\\
G\in\Y
\quad&\Longrightarrow\quad
G^*,\EE^1_{\M^{\op}}(G),\ldots,
\EE^{n+1}_{\M^{\op}}(G)\in\X.
\end{align*}
We use these implications frequently.

\begin{proposition}\label{3.7}
Let $\X\subseteq\modd\M$ satisfy the conditions \Res{} and \Grd, and $A,T\in\X$ with $T^*=0$.
Then every morphism $f:A\to T$ is admissible in $\X$ with $\Imm(f)^*=0$.
\begin{proof}
Suppose first that $A=P$ is a representable functor. Choose a projective presentation $P_1\xrightarrow{d}P_0\xrightarrow{e}T\to 0$.
There exists a morphism $g:P\to P_0$ such that $f=eg$. Then we obtain the following projective presentation for $C:=\Coker(f)$:
\[
P_1\oplus P\xrightarrow{(d,g)}P_0\to C\to 0.
\]
Taking transposes, we obtain the exact sequence
\[
P_0^*\xrightarrow{\binom{d^*}{g^*}}P_1^*\oplus P^*\to\Tr(C)\to 0.
\]
Note that $d^*:P_0^*\to P_1^*$ is a monomorphism because $T^*=0$. Thus, we obtain the following pushout diagram with exact rows:
\[
\begin{tikzcd}[column sep=large,row sep=large]
0 \arrow[r] & P_0^* \arrow[r,"d^*"] \arrow[d,"-g^*"'] & P_1^* \arrow[r] \arrow[d] & \Tr(T) \arrow[r] \arrow[d,equal] & 0 \\
0 \arrow[r] & P^* \arrow[r] & \Tr(C) \arrow[r] & \Tr(T) \arrow[r] & 0.
\end{tikzcd}
\]
Since $P^*,\Tr(T)\in\Y$ and $\Y$ is closed under extensions, we have $\Tr(C)\in\Y$, and hence $C\in\X$.

For a general $A\in\X$, choose an epimorphism $p:P\twoheadrightarrow A$ with $P$ representable. Since $f$ and $fp$ have the same cokernel, we again have $C\in\X$. Since $\X$ is resolving, the epimorphism $T\to C$ in $\Mod\M$ has kernel $I:=\Imm(f)$ in $\X$; similarly, $\Ker(A\to I)$ lies in $\X$. Thus $f$ is admissible in $\X$.

It remains to show that $I^*=0$. Consider the short exact sequence
\[
0\to I\to T\to C\to 0.
\]
Since $T^*=0$, we have $C^*=0$. Thus, by \Grd, we have $\EE^1_{\M}(C)=0$. Applying $(-)^*$ to the above short exact sequence gives $I^*=0$.
\end{proof}
\end{proposition}

\begin{proposition}\label{3.8}
Let $\X\subseteq\modd\M$ satisfy the condition \Res{}. Then the subcategory $\proj(\X)$, consisting of representable functors, is admissibly covariantly finite.
\begin{proof}
Let $F\in\X$ and $P_1\to P_0\to F\to 0$ be a projective presentation for $F$ by representable functors.
Thus, we have the following exact sequence in $\Y$ by Proposition \ref{3.6}:
\[
0\to F^*\to P_0^*\to P_1^*\to\Tr(F)\to0
\]
Choose a deflation $a^*:P^*\rightarrow F^*$ in $\Y$ with $P$ representable.
By Yoneda's lemma, $a^*$ is induced by a morphism $a: F\to P$, and because $a^*$ is an epimorphism, $a$ is a left $\proj(\X)$-approximation.

Set $C:=\Coker(a)$. So we have the exact sequence $P_0\rightarrow P\to C\to 0$, where the first morphism is the composition $P_0\twoheadrightarrow F\xrightarrow{a}P$.  Then
\[
\Tr(C)\cong\Coker(P^*\to P_0^*)
\cong P_0^*/F^*\cong\Omega(\Tr(F))\in\Y.
\]
Thus $C\in\X$. As in the proof of Proposition \ref{3.7}, since $\X$ is resolving, both $\Imm(a)$ and $\Ker(a)$ belong to $\X$. Hence $a$ is admissible in $\X$, and consequently $\proj(\X)$ is admissibly covariantly finite in $\X$.
\end{proof}
\end{proposition}

\begin{proposition}\label{3.9}
Let $\X\subseteq \modd\M$ satisfy the condition \Res, and let $F\in\X$. Using the notation of Proposition \ref{3.6} we have the following.
\begin{itemize}
\item[(1)]
For every $i\in\{1,\ldots,n+1\}$, the morphism $T_i^*\to E_i^*$ is zero.
\item[(2)]
For every $i\in\{1,\ldots,n\}$ we have a monomorphism $E_i^*\hookrightarrow \EE^2_{\M^{\op}}(T_{i+1})$.
\end{itemize}
\begin{proof}
Put $P_{n+2}:=0$ and $d_{n+2}:=0$.
Let $f:T_i\to Q$ be an arbitrary morphism to a representable functor $Q$, and let $\pi:P_i^*\twoheadrightarrow T_i$ be the canonical epimorphism.
\[
\begin{tikzcd}[column sep=large,row sep=large]
P_{i-1}^* \arrow[r,"d_i^*"] & P_i^* \arrow[r,"d_{i+1}^*"] \arrow[dr,"\pi"'] & P_{i+1}^* \arrow[dd,dashed,bend left=18,"g"] \\
& & T_i \arrow[d,"f"'] \\
& & Q
\end{tikzcd}
\]
Clearly $f\pi d_i^*=0$. Applying $(-)^*$ and identifying the representable functors with their double duals, we obtain $d_i(f\pi)^*=0$. Since $\Ker(d_i)=\operatorname{Im}(d_{i+1})$ and $Q^*$ is projective, there exists a morphism $h:Q^*\to P_{i+1}$ such that $(f\pi)^*=d_{i+1}h$. Applying $(-)^*$ again gives $f\pi=h^*d_{i+1}^*$. Thus the dashed morphism $g:=h^*$ exists (under the canonical identifications), making the diagram commutative. Since $E_i=\pi(\Ker(d_{i+1}^*))$, the morphism $f$ vanishes on $E_i\subseteq T_i$. This proves (1).

The long exact sequence associated with the short exact sequence \eqref{ses2} yields, using (1), a monomorphism
\[
E_i^*\hookrightarrow\EE^1_{\M^{\op}}(B_{i+1}).
\]
Moreover, the short exact sequence \eqref{ses1} with index $i+1$ implies that
\[
\EE^1_{\M^{\op}}(B_{i+1})\cong\EE^2_{\M^{\op}}(T_{i+1})
\qquad(i\in\{1,\ldots,n\}),
\]
since $P_{i+1}^*$ is projective. This completes the proof of (2).
\end{proof}
\end{proposition}

\begin{proposition}\label{3.10}
Let $\X\subseteq \modd\M$ satisfy the conditions \Res{} and \Grd{} and let $F\in\X$. Using the notation of Proposition \ref{3.6} for every $j\in\{2,\ldots,n+1\}$ we have the following.
\begin{itemize}
\item[(1)]
$\EE_{\M^{\op}}^q(T_j)=0$ for all $q\in\{1,\ldots,j-1\}$.
\item[(2)]
$E_j^*=0$.
\end{itemize}
\begin{proof}
The proof is by backward induction on $j$. Since $T_{n+1}=E_{n+1}=\Coker(d_{n+1}^*)$, we have
\[
T_{n+1}^*=E_{n+1}^*\cong\Ker(d_{n+1}^{**})\cong\Ker(d_{n+1})=0.
\]
Since $T_{n+1}\in\Y$, by \Grd{} we have
\[
\EE^q_{\M^{\op}}(T_{n+1})=0\qquad(q\in\{1,\ldots,n\}).
\]

If $n=1$, the proof is complete. Now let $n\geq 2$, $j\in\{2,\ldots,n\}$, and assume that $\EE^q_{\M^{\op}}(T_{j+1})=0$ for all $q\in\{1,\ldots,j\}$. By Proposition \ref{3.9}(2), $E_j^*=0$. Since $E_j\in\Y$, by \Grd{} we have
\[
\EE^q_{\M^{\op}}(E_j)=0\qquad(q\in\{0,\ldots,n\}).
\]
Then the long exact sequences associated with the short exact sequences \eqref{ses1} and \eqref{ses2} yield
\[
\EE^q_{\M^{\op}}(T_j)
\cong\EE^q_{\M^{\op}}(B_{j+1})
\cong\EE^{q+1}_{\M^{\op}}(T_{j+1})=0
\qquad(q\in\{1,\ldots,j-1\}).
\]
This completes the induction.
\end{proof}
\end{proposition}
The following proposition extends Proposition \ref{3.10}(2) to the case $j=1$.

\begin{proposition}\label{3.11}
Let $\X\subseteq \modd\M$ satisfy the conditions \Res{} and \Grd{} and let $F\in\X$. Using the notation of Proposition \ref{3.6} we have $E_1^*=0$.
\begin{proof}
By Proposition \ref{3.9}(2), we have $E_1^*\hookrightarrow\EE^2_{\M^{\op}}(T_2)$. By Proposition \ref{3.10}(2) and \Grd, we have
\[
\EE^q_{\M^{\op}}(E_i)=0
\qquad(q\in\{0,\ldots,n\},\ i\in\{2,\ldots,n\}).
\]
Thus, for every $i\in\{2,\ldots,n\}$, the long exact sequences associated with the short exact sequences \eqref{ses1} and \eqref{ses2} yield
\[
\EE^i_{\M^{\op}}(T_i)\cong
\EE^i_{\M^{\op}}(B_{i+1})\cong
\EE^{i+1}_{\M^{\op}}(T_{i+1}).
\]
Consequently, we have a monomorphism
\begin{equation*}
\alpha:E_1^*\hookrightarrow T:=\EE^{n+1}_{\M^{\op}}(T_{n+1}).
\end{equation*}
Since $E_1,T_{n+1}\in\Y$, we have $E_1^*,T\in\X$ by the dual of Proposition \ref{3.6}. Moreover, choosing a projective resolution of $T_{n+1}$ by representable functors of the form
\[
0\to Q_{n+1}\xrightarrow{\delta}Q_n\to\cdots\to Q_0\to T_{n+1}\to 0,
\]
we obtain $T\cong\Coker(\delta^*)$, and hence
\[
T^*\cong\Ker(\delta^{**})\cong\Ker(\delta)=0.
\]
Therefore, by Proposition \ref{3.7}, $\alpha$ is admissible with $\Imm(\alpha)^*\cong E_1^{**}=0$. If $E_1^*\neq0$, the dual of a projective presentation of $E_1$ gives a nonzero monomorphism from $E_1^*$ to a representable functor, contradicting $E_1^{**}=0$. Thus $E_1^*=0$.
\end{proof}
\end{proposition}

\begin{proposition}\label{3.12}
Let $\X\subseteq\modd\M$ satisfy the conditions \Res{} and \Grd. Then $({}^{\bot}\PP,\cogen(\PP))$ is a torsion pair in $\X$.
\begin{proof}
It is clear that $\Hom_{\X}({}^{\bot}\PP,\cogen(\PP))=0$.
Let $F\in\X$ and let $a:F\to P$ be an admissible left $\PP$-approximation provided by Proposition \ref{3.8}. Put $I:=\Imm(a)$ and $K:=\Ker(a)$, and consider the following short exact sequence in $\X$:
\[
0\to K\to F\to I\to 0.
\]
Clearly, $I\in\cogen(\PP)$. Thus, it remains to show that $K^*=0$. Since $a^*:P^*\to F^*$ is an epimorphism, $a^{**}:F^{**}\to P^{**}$ is a monomorphism. By the naturality of the evaluation morphism, we have the following commutative square:
\[
\begin{tikzcd}[row sep=large,column sep=large]
F \arrow[r,"\ev_F"] \arrow[d,"a"'] & F^{**} \arrow[d,"a^{**}"]\\
P \arrow[r,"\ev_P"'] & P^{**}.
\end{tikzcd}
\]
Since $\ev_P$ is an isomorphism and $a^{**}$ is a monomorphism, by \eqref{eq:AB} we have
\[
K=\Ker(a)\cong\Ker(\ev_F)\cong\EE^1_{\M^{\op}}(\Tr(F)).
\]
Since $\Tr(F)\in\Y$, the dual of Proposition \ref{3.11} yields $K^*=0$, as desired.
\end{proof}
\end{proposition}

We are now ready to show that the conditions
\Res{} and \Grd{} ensure that $\X$ is an $n$-Auslander exact category.

\begin{theorem}\label{3.13}
Let $\X\subseteq\modd\M$ satisfy the conditions \Res{} and \Grd. Then $\X$ is an $n$-Auslander exact category. Furthermore, $\E:=\X/{}^{\bot}\PP$ is idempotent complete, where $\PP:=\proj(\X)$.
\begin{proof}
Since $\X$ is a resolving subcategory of $\PP^{n+1}(\M)$, it contains all representable functors and is closed under syzygies. Thus, every object of $\X$ admits a projective resolution in $\X$ by representable functors of length at most $n+1$. In particular, $\X$ has enough projective objects and $\gldim(\X)\leq n+1$.

Moreover, since these projective resolutions are also projective resolutions in $\Mod\M$, by \Grd{} we have
\[
\Ext^i_{\X}(T,P)\cong\Ext^i_{\Mod\M}(T,P)=0
\]
for every $T\in{}^\perp\PP$, $P\in\PP$, and $i\in\{1,\ldots,n\}$. The remaining conditions of Definition \ref{2.13} follow from Propositions \ref{3.12}, \ref{3.7}, and \ref{3.8}. Therefore, $\X$ is an $n$-Auslander exact category.

Now we prove that $\E$ is idempotent complete. By the higher Auslander correspondence (Theorem \ref{2.14}), $\E$ has an $n$-cluster tilting subcategory $\mathcal{N}$ such that $\X\simeq\modd_{\adm}\mathcal{N}$ as exact categories. Since $\X$ is closed under direct summands in $\Mod\M$, it is idempotent complete. Hence, by Lemma \ref{3.1}, $\E$ is also idempotent complete.
\end{proof}
\end{theorem}

\begin{proof}[Proof of Theorem \ref{3.5}]
As we mentioned after Theorem \ref{3.5}, the assignment
\[
\Phi:(\E,j)\longmapsto\X_j
\]
is well-defined on equivalence classes of pairs.

Conversely, let $\X\subseteq\modd\M$ satisfy \Res{} and \Grd.
By Theorem \ref{3.13}, $\X$ is an $n$-Auslander exact category and
$\E_{\X}:=\X/{}^\perp\proj(\X)$ is idempotent complete. By Theorem \ref{2.14}, the composition
\[
j_{\X}:\M\xrightarrow{h}\X\xrightarrow{Q}\E_{\X},
\]
where $h$ is the Yoneda embedding and $Q$ is the localization functor,
is fully faithful and its essential image is an $n$-cluster tilting
subcategory of $\E_{\X}$. This gives the assignment
\[
\Psi:\X\longmapsto(\E_{\X},j_{\X}).
\]

We show that these assignments are mutually inverse.
Let $\X$ satisfy \Res{} and \Grd. Since $Q$ preserves and reflects
admissible morphisms, for any morphism $f:M\to N$ in $\M$,
the morphism $j_{\X}(f)$ is admissible in $\E_{\X}$ if and only if
$h(f)$ is admissible in $\X$. Moreover, since $\X$ is resolving,
$h(f)$ is admissible in $\X$ if and only if $\Coker(h(f))\in\X$:
if the cokernel belongs to $\X$, then so do the image and kernel
of $h(f)$ by closure under kernels of deflations.
Consequently, $\X_{j_{\X}}=\X$, which proves that $\Phi\Psi=\Id$.

Now let $(\E,j)$ be a pair as in the statement. Under the identification
of $\M$ with $j(\M)$ induced by $j$, Lemma \ref{2.12} and Remark \ref{2.15}
provide an exact equivalence
\[
H:\E_{\X_{j}}\xrightarrow{\sim}\E
\]
induced by the left adjoint $\LL_j$ of the relative Yoneda functor
\begin{align*}
 \Upsilon_j:&\E\longrightarrow\X_j\\
\qquad &E\longmapsto\Hom_{\E}(j(-),E)   
\end{align*}
such that $H\circ Q\cong \LL_j$. Since $j$ is fully faithful, we have a natural isomorphism $\Upsilon_j\circ j\cong h$. Moreover, by Lemma \ref{2.12} we have $\LL_j\Upsilon_j\cong\Id_{\E}$. Hence
\[
H\circ j_{\X_j}\cong \LL_j\circ h
\cong \LL_j\circ\Upsilon_j\circ j\cong j.
\]
Thus the pairs $(\E_{\X_j},j_{\X_j})$ and $(\E,j)$ are equivalent.
This proves that $\Psi\Phi=\Id$ and completes the proof.
\end{proof}

As a corollary, we obtain the following classification of $n$-exact structures on $\M$.

\begin{corollary}\label{3.14}
Let $\M$ be an idempotent complete additive category.
There exists a bijection between:
\begin{itemize}
\item[(1)]
$n$-exact structures on $\M$.
\item[(2)]
Subcategories $\X\subseteq\modd\M$ satisfying \Res{} and \Grd.
\end{itemize}
Furthermore, given a subcategory $\X\subseteq\modd\M$ satisfying \Res{} and \Grd, the corresponding $n$-exact structure is given as follows.
A complex
\begin{equation}\label{nx}
X^{\bullet}:X^0\xrightarrow{f^0} X^1\xrightarrow{f^1}\cdots\xrightarrow{f^{n-1}} X^n\xrightarrow{f^n}X^{n+1}
\end{equation}
is an admissible $n$-exact sequence if and only if it satisfies one of the following equivalent conditions.
\begin{itemize}
\item[(a)]
$X^{\bullet}$ is a left $n$-exact sequence and
\begin{equation}\label{cok}
\Coker(\Hom_{\M}(-,f^n))\in \X \text{ and } \Coker(\Hom_{\M}(-,f^n))^*=0 
\end{equation}
\item[(b)]
$X^{\bullet}$ is a left $n$-exact sequence, $f^n$ is an epimorphism and
\begin{equation}\label{cok2}
\Coker(\Hom_{\M}(-,f^n))\in \X 
\end{equation}
\end{itemize}
\begin{proof}
By \cite[Theorem 2.6, Corollary 5.6 and Remark 5.9]{Kv}, every idempotent complete $n$-exact category is equivalent, as an $n$-exact category, to an $n$-cluster tilting subcategory of an idempotent complete exact category.
Moreover, by \cite[Corollary 6.9]{Kv}, any $n$-exact equivalence between such subcategories extends to an exact equivalence between their ambient exact categories. It follows that the $n$-exact structures on $\M$ correspond bijectively to the equivalence classes of pairs $(\E,j)$ in Theorem \ref{3.5}. Thus the desired bijection follows from Theorem \ref{3.5}.

Now let $\X\subseteq\modd\M$ satisfy \Res{} and \Grd{} and consider the functor
\[
j:\M\xrightarrow{h}\X\xrightarrow{Q}\E:=\X/{}^\perp\PP,
\]
where $h$ is the Yoneda embedding, $Q$ is the localization functor, and $\PP:=\proj(\X)$.
By Theorems \ref{3.13} and \ref{2.14}, $j(\M)$ is an $n$-cluster tilting subcategory of the idempotent complete exact category $\E$.
By \cite[Theorem 2.6]{Kv} the corresponding $n$-exact structure on $\M$ consists of the complexes \eqref{nx} for which
\begin{equation}\label{nx0}
0\to j(X^0)\xrightarrow{j(f^0)} j(X^1)\xrightarrow{j(f^1)}\cdots\xrightarrow{j(f^{n-1})} j(X^n)\xrightarrow{j(f^n)}j(X^{n+1})\to 0
\end{equation}
is an exact sequence in $\E$.

Put $F:=\Coker(\Hom_{\M}(-,f^n))$. Dualizing its projective presentation yields an exact sequence
\[
0\to F^*\to\Hom_{\M}(X^{n+1},-)
\xrightarrow{\Hom_{\M}(f^n,-)}\Hom_{\M}(X^n,-).
\]
Hence $F^*=0$ if and only if $f^n$ is an epimorphism in $\M$. This proves the equivalence of (a) and (b).

Let \eqref{nx} be a left $n$-exact sequence satisfying (a). Then we have the exact sequence
\[
0\rightarrow \Hom_{\M}(-,X^0)\rightarrow \cdots\rightarrow\Hom_{\M}(-,X^n)\rightarrow \Hom_{\M}(-,X^{n+1})\rightarrow F\rightarrow 0
\]
in $\Mod\M$.
Because $F\in\X$ and $\X$ is a resolving subcategory, this is an exact sequence in $\X$.
Applying the exact functor $Q$ and using $F\in {}^{\bot}\PP$ we obtain the exact sequence \eqref{nx0}.

Conversely, suppose that \eqref{nx0} is exact in $\E$. By \cite[Theorem 2.6]{Kv},
$X^\bullet$ is an $n$-exact sequence in $\M$.
In particular, it is a left $n$-exact sequence and $f^n$ is an epimorphism. Moreover, since
$j(f^n)$ is a deflation in $\E$ and $\X_j=\X$ by the proof of Theorem \ref{3.5}, we have
\[
\Coker(\Hom_{\M}(-,f^n))\in\X.
\]
Thus condition (b) holds.
\end{proof}
\end{corollary}

\section*{Acknowledgments}
Ramin Ebrahimi is supported by the National Natural Science Foundation of China (Grant
No. W2633020).
Jiaqun Wei is supported by the National Natural Science Foundation of China (Grant Nos. 12571042, 12271249) and the Natural Science Foundation of Zhejiang Province (Grant No. LZ25A010002).

\section*{Declaration}
The authors declare that they have no conflicts of interest.

\section*{Declaration of generative AI and
AI-assisted technologies in the manuscript
preparation process}
The mathematical results and their proofs were developed by the authors. During the preparation of the manuscript, ChatGPT was used to assist in reviewing the arguments, improving the presentation of the article, and preparing \LaTeX{} text.
The authors take full responsibility for the mathematical correctness and final content of the paper.

\end{document}